\documentclass[12pt]{amsart}
\usepackage{amsthm,amsfonts}
\usepackage{amsmath,amssymb,amsfonts}
\usepackage{xcolor}
\newtheorem{theorem}{Theorem}[section]
\newtheorem{definition}{Definition}[section]
\newtheorem{proposition}{Proposition}[section]
\newtheorem{remark}{Remark}[section]
\newtheorem{examples}{Examples}[section]
\newtheorem*{assump}{Assumptions}
\newtheorem{lemma}{Lemma}[section]
\newtheorem{cor}{Corollary}[section]
\numberwithin{equation}{section}
\usepackage[colorlinks=true]{hyperref}
\hypersetup{urlcolor=blue, citecolor=red}
\usepackage{enumerate}
\usepackage{enumitem}

\usepackage[colorlinks=true]{hyperref}
\hypersetup{urlcolor=blue, citecolor=red}

\usepackage[capitalize,nameinlink,noabbrev]{cleveref}
\usepackage[left=2cm,right=2cm, top=2cm,bottom=2cm]{geometry}

\newcommand{\mR}{\mathcal R}

\newcommand{\dom}{\mathbb U}

\newcommand{\pspace}{\mathbb X}

\newcommand{\planar}{\mathcal P}
\newcommand{\supp}{\mbox{supp }}
\renewcommand{\tilde}{\widetilde}

\newcommand{\ds}{\displaystyle}

\newcommand{\loc}{{\scriptscriptstyle{\mathrm{loc}}}}
\newcommand{\per}{{\scriptscriptstyle{\mathrm{per}}}}

\DeclareMathOperator{\curl}{curl}
\DeclareMathOperator{\dv}{div}

\title[Global existence of weak helical solution]{Global existence of weak solutions of the helical incompressible Euler equations with no concentrations}

\author[A. C. Bronzi]{A. C. Bronzi}
\address[A. C. Bronzi]{
Instituto de Matem\'atica, Estat\'istica e Computa\c c\~ao Cient\'ifica\\
Universidade Estadual de Campinas\\
Cidade Universitária Zeferino Vaz\\
13083-859 Campinas, SP -- Brasil.}
\email{acbronzi@unicamp.br}

\author[M. C. Lopes Filho]{M. C. Lopes Filho}
\address[M. C. Lopes Filho]{Instituto de Matem\'atica\\ 
Universidade Federal do Rio de Janeiro\\
Cidade Universit\'aria -- Ilha do Fund\~ao\\
Caixa Postal 68530\\
21941-909 Rio de Janeiro, RJ -- Brasil.}
\email{mlopes@im.ufrj.br}

\author[H. J. Nussenzveig Lopes]{H. J. Nussenzveig Lopes}
\address[H. J. Nussenzveig Lopes]{Instituto de Matem\'atica\\
Universidade Federal do Rio de Janeiro\\
Cidade Universit\'aria -- Ilha do Fund\~ao\\
Caixa Postal 68530\\
21941-909 Rio de Janeiro, RJ  -- Brasil.}
\email{hlopes@im.ufrj.br}

\begin{document}

\begin{abstract}
The purpose of this note is to establish existence of weak solutions for the three-dimensional incompressible Euler equations with helical symmetry and no helical swirl. We seek results in which approximate solution sequences converge strongly in energy norm, with minimal assumptions on the regularity of the initial vorticity. This extends the result in \cite{JLN17}, with initial vorticity $p$-integrable, $p>1$, to larger classes, which includes initial vorticity in $L(\log L)^{1/2}$.  
\end{abstract}


\maketitle
\section{Introduction}

This note concerns certain weak solutions of the 3D incompressible Euler equations. In general this system is given by:

\begin{equation} \label{eq:euler}
    \left\{ \begin{array}{l}
            \partial_t u + (u \cdot \nabla) u = - \nabla p,\\
            \dv u = 0,
            \end{array}
    \right.
\end{equation}
where $u = (u_1 ,u_2, u_3)$ is the fluid velocity, and $p$ is the pressure.

We will prove existence of weak solutions to \eqref{eq:euler} with helical symmetry  and vanishing swirl, for which the initial vorticity is compactly supported and belongs to a rearrangement-invariant Banach space which is compactly embedded in $H^{-1}$. Our result represents an extension of work by Q. Jiu, J. Li and D. Niu, on  existence of weak solutions for initial vorticity in $L^p$, $p>1$, see \cite{JLN17}. 

Helical flows appear naturally as the fluid motion generated by rotating blades. Mathematically, the helical groups are one-dimensional subgroups of the three-dimensional Euclidean group of rigid transformations of $\mathbb{R}^3$, generated by a combined rotation around an axis and a translation along the same axis. Such symmetry is preserved by the Euler and Navier-Stokes evolution, giving rise to {\it helical flows}. One special class of helical flows, which are also preserved under the Euler equations, are those for which the velocity is pointwise orthogonal to the helices (the orbits of action of the symmetry group). Such flows are said to have {\it vanishing helical swirl}. 

We adapt techniques developed in \cite{LLT00} for the incompressible 2D Euler equations. One key difficulty is that the symmetry reduced two-dimensional vorticity is transported by a vector field which is not divergence-free.

There is significant literature concerning helical flows, both viscous and inviscid. We mention explicitly well-posedness of solutions for the Euler equations, see \cite{Dutrifoy,ET09} and we refer the reader to the introductions  of \cite{BLL15,ET09,JLN17} for a broader overview.

\section{Preliminaries}

\subsection{Helical flows}
In this section we give basic definitions regarding helical flows and, for convenience of the reader, we recall well-known results; this material is taken mainly from \cite{ET09}, \cite{LMNNT14}.

Let us fix some notation. Let $\kappa$ be a positive constant, and define $\dom=\mathbb R^2\times (-\pi\kappa, \pi\kappa)$. We denote by $L^p_{\per}(\dom)$ and $H^s_{\per}(\dom)$ the spaces of functions
$f: \mathbb R^3\rightarrow \mathbb R$ which are $2\pi\kappa$-periodic with respect to the vertical component, and belong to $L^p(\mathcal O)$ and $H^s(\mathcal O)$, respectively, for all open sets of the form $\mathcal O = \mathbb R^2\times I$, with $I\subset \mathbb R$ a bounded open interval. Given a function space $X$, the subscript $c$ in $X_c$ denotes compactly supported functions in $X$. For each $n \in \mathbb{N}$, $M_{n\times n}$ denotes the set of $n\times n$ matrices with real entries.

For $x\in \mathbb R^2$ we denote by $x^\perp$ the counterclockwise rotation of $x$; that is, if $x=(x_1,x_2)$ then $x^\perp=(-x_2,x_1)$. For $x\in\mathbb R^3$ we denote by $x_H$ the horizontal part of $x$, that is, if $x=(x_1,x_2,x_3)$ then $x_H=(x_1,x_2)$. The notation $\nabla^\perp$ stands for the differential operator $\nabla^\perp =(-\partial_{x_2},\partial_{x_1})$.

The matrix $M_\theta \in M_{3 \times 3}$ defined below is the rotation by an angle $\theta$ in $\mathbb R^3$ around the $x_3$-axis:

\begin{equation}\label{defM}
 M_{\theta}=\left(\begin{array}{ccc}
 \cos \theta &\sin \theta & 0\\
 -\sin \theta & \cos \theta & 0\\
 0&0&1
\end{array}\right).
\end{equation}
We denote by $S_\theta$ the superposition of $M_\theta$ with a translation along the $x_3$-axis of size $\kappa \theta$:
\begin{equation}\label{superposition}
S_\theta(x)=M_\theta \, x +\left(\begin{array}{c}
0\\
0\\
\kappa\theta
\end{array}\right).
\end{equation}

Also, we denote by $m_\theta \in M_{2\times 2}$ the counterclockwise rotation, in $\mathbb R^2$,  by an angle $\theta$,  with respect to the $x_1$-axis:
\begin{equation}\label{defm}
m_\theta=\left(\begin{array}{cc}
\cos \theta&-\sin \theta\\
\sin \theta& \cos \theta
\end{array}\right).
\end{equation}

\begin{definition}
A vector field $u: \mathbb R^3\rightarrow \mathbb R^3$ is said to be helical if and only if
\begin{equation}\label{helical_def_u}
u(S_\theta (x))=M_\theta \, u(x), \quad \mbox{ for all } \theta\in \mathbb R \mbox{ and } x\in \mathbb R^3.
\end{equation}
A scalar function $p: \mathbb R^3\rightarrow \mathbb R$ is called helical if and only if
\begin{equation}\label{helical_def_p}
p(S_\theta (x))=p(x), \quad \mbox{ for all } \theta\in \mathbb R \mbox{ and } x\in \mathbb R^3.
\end{equation}
\end{definition}

A helical vector field is always $2\pi\kappa$-periodic with respect to the third component.

Next, we state relevant properties of helical flows, the proofs of which can be found in \cite{LMNNT14}.

\begin{proposition}{\textnormal{(\cite[Proposition 2.1]{LMNNT14})}}\label{planar}
Let $u=u(x)$ be a smooth helical vector field and let $p=p(x)$ be a smooth
helical function, where $x=(x_1,x_2,x_3)$. Then there exist unique $U=U(y)=(U_1,U_2,U_3)
(y_1, y_2)$ and $q = q(y_1, y_2)$  such that
\begin{equation}\label{uph}
u(x) = M_{x_3/\kappa}U(y(x)),\;  p(x) = q(y(x)), \mbox{ where } y(x)=m_{x_3/\kappa}(x_1,x_2),
\end{equation}
with $M_{x_3/\kappa}$ and $m_{x_3/\kappa}$ given in \eqref{defM} and \eqref{defm}, respectively, with $\theta = x_3/\kappa$.
Conversely, if $u$ and $p$ are defined through \eqref{uph} for some $U = U(y_1, y_2)$ and $q = q(y_1, y_2)$,
then $u$ is a helical vector field and $p$ is a helical scalar function.
\end{proposition}

\begin{remark} \label{rem:planarization} It is easy to see that if $u$ is a helical vector field, then
$u(x)=M_{x_3/\kappa}u(m_{x_3/\kappa}x_H, 0)$, for all $x=(x_1,x_2,x_3)\in \mathbb R^3$, where $x_H=(x_1,x_2)$. Similarly, if $p=p(x)$ is a helical function then $p(x)=p(m_{x_3/\kappa}x_H, 0)$, for all $x=(x_1,x_2,x_3)\in \mathbb R^3$. Hence $U$, $q$ from \cref{planar} are given by $U(y)=u(y,0)$ and $q(y)=p(y,0)$. In summary, helical vector fields and helical functions can be completely described through their restrictions to the plane $\{x_3=0\}$.
\end{remark}

\begin{definition}
Let $u$ be a helical vector field. The scalar function $u \cdot \xi$, where $\xi = \xi(x_1,x_2,x_3):=(x_2,-x_1,\kappa)$, is the  \textit{helical swirl} of the flow induced by $u$. 
\end{definition}

The helical swirl is a conserved quantity for the Euler evolution, see \cite[Lemma 2.7]{ET09}.

In this work we will be concerned with helical flows with vanishing helical swirl, i.e.,
\begin{equation}\label{van_swirl}
u\cdot \xi \equiv u(x)\cdot \xi(x)=0, \quad \mbox{ for all } x\in\mathbb R^3.
\end{equation}
Helical flows with vanishing helical swirl satisfy, in particular, that $u_3(x) = (1/\kappa)\, x_H ^\perp \cdot u_H$, where $u_H=(u_1,u_2)$.

An important feature of helical flows with vanishing helical swirl is that the third component of the vorticity is transported by a divergence-free vector field, as stated in the next proposition. 

\begin{proposition}{\textnormal{(\cite[Lemma 2.11 and Corollary 2.13]{ET09})}}\label{prop:omega3}
Let $u=u(t,x)$ be a smooth solution of \eqref{eq:euler}, helical and with vanishing helical swirl, and let $\omega=\curl u$. Then, $\omega (t,x)=\omega_3(t,x)\xi (x)/\kappa$, $\omega_3$ is a helical function and
\begin{equation}\label{vortw3}
  \partial_t \omega_3+u\cdot \nabla \omega_3=0.
\end{equation}
\end{proposition}

Using the result above we note that the vortex dynamics of helical flows with vanishing helical swirl is dictated by the dynamics of the third component of vorticity. We will concentrate on vorticities with vanishing integrals, since otherwise, the corresponding velocity is not square-integrable and, in fact, does not decay at infinity (see \cref{lemma:L2velocity_zero_mean}). The next lemma will be a useful technical tool.

\begin{lemma} \label{lem:w3intzeroWintzero} Let $w \in L^1( \dom)$ be a helical function with integral zero. Then the vector field given by $W(x)=w(x)\xi(x)$ has integral zero. 
\end{lemma}
\begin{proof}
By hypothesis, the last component of $W$ has integral zero. For the first two components, note that, according to \cref{planar}, as $w$ is assumed to be a helical function, there exists $\Omega=\Omega(y_1,y_2)$ such that $w(x_1,x_2,x_3)=\Omega(m_{x_3/\kappa}(x_1,x_2))$.

We integrate $(W_1,W_2)$ over $\dom$ and change variables to $(y_1,y_2)=m_{-x_3/\kappa}(x_1,x_2)$  to obtain 
\begin{align*}
\int_{\dom} & (W_1(x), W_2(x))dx  = \int_{\dom} w(x)(-x_2,x_1)dx \\ 
& =\int_{\dom} \Omega(y_1,y_2)(-y_1\sin(x_3/\kappa)-y_2\cos(x_3/\kappa),y_1\cos(x_3/\kappa)-y_2\sin(x_3/\kappa))dy_1dy_2dx_3.   
\end{align*}
Then, integrating first with respect to $x_3$ and using that both the cosine and sine functions have vanishing integral over their period, we obtain the desired result. 
\end{proof}

\vspace{1cm}

Let $f\in L_{\per}^1(\dom)$. The Fourier Transform of $f$ on $\dom$ is given by 
\[ \hat f = \hat f (\eta, n)=\frac{1}{(2\pi\kappa)^2}\int_{-\pi \kappa}^{\pi \kappa}\int_{\mathbb R^2}f(x)e^{-\frac{i}{\kappa}(\eta\cdot x_H+nx_3)}dx_H dx_3, \]
for each $\eta \in\mathbb R^2$ and $n\in\mathbb Z$.

Recall the notation for tempered distributions on $\dom$, $\mathcal{S}^\prime(\dom)$.

\begin{lemma}\label{lemma:L2_u_estimate} Let $\omega \in H^{-1}_{\per,c}(\dom) \cap L^1(\dom)$ and assume that $\ds{\int_{\dom}} \omega = 0$. Let $u \in \mathcal{S}^\prime(\dom)$ satisfy  $\dv u=0$ and $\curl u = \omega$. Then $u\in L_{\per}^2(\dom)$ and $\|u\|_{L_{\per}^2(\dom)}\leq C(\|\omega\|_{H_{\per}^{-1}(\dom)}+\|\omega\|_{L_{\per}^1(\dom)})$, where $C$ depends only on the size of the support of $\omega$.
\end{lemma}
\begin{proof}
By density it is enough to consider $\omega \in \mathcal C_{\per,c}^\infty(\dom)$. 

Let us start by observing that, in frequency space, the divergence-free condition on $u$ together with the definition of vorticity as its curl, leads to the system
\begin{eqnarray}\label{eq:fourier-div-curl}    
\left\{\begin{array}{l}
\ds{ \frac{i}{\kappa}(\eta,n)\cdot \hat u(\eta,n)=0}\\ \\
\ds{ \frac{i}{\kappa}((\eta,n)\times \hat u(\eta,n))=\hat\omega(\eta,n).}
\end{array}
\right.
\end{eqnarray}

Taking the vector product of the second equation with $\overline{\hat u(\eta,n)}$ on the left, using the identity $A\times B\times C=(A\cdot C)B-(A\cdot B)C$ and, also, the first equation yields
\[\overline{\hat u(\eta,n)} \times \hat \omega (\eta,n)=\frac{i}{\kappa} \overline{(\hat u(\eta,n)}\times (\eta,n) \times \hat u(\eta,n))=\frac{i}{\kappa}|\hat u(\eta,n)|^2(\eta,n).\]

Hence 
\[|\hat u(\eta,n)|^2=-i\kappa \frac{(\overline{\hat u(\eta, n)}\times \hat\omega(\eta,n))\cdot (\eta, n)}{|(\eta,n)|^2}.\]

The Plancherel theorem then gives  
\[\|u\|^2_{L_{\per}^2(\dom)}=\sum_{n\in\mathbb Z}\int_{\mathbb R^2}|\hat u(\eta, n)|^2d\eta\leq \kappa^2\sum_{n\in\mathbb Z}\int_{\mathbb R^2} \frac{|\hat u(\eta, n)||\hat\omega(\eta,n)|}{|(\eta,n)|}d\eta.\]
If $n\neq 0$ then $2|(\eta,n)|^2\geq 1+|(\eta,n)|^2$, so that 
\begin{eqnarray*}
\sum_{n\in\mathbb Z\setminus\{0\}}\int_{\mathbb R^2} \frac{|\hat u(\eta, n)||\hat\omega(\eta,n)|}{|(\eta,n)|}d\eta &\leq &\left(\sum_{n\in\mathbb Z\setminus\{0\}}\int_{\mathbb R^2} |\hat u(\eta,n)|^2d\eta\right)^{1/2}\left(2\sum_{n\in\mathbb Z\setminus\{0\}}\int_{\mathbb R^2} \frac{|\hat\omega(\eta,n)|^2}{1+|(\eta,n)|^2}d\eta\right)^{1/2} \\
&\leq & C\|u\|_{L_{\per}^2(\dom)}\|\omega\|_{H_{\per}^{-1}(\dom)}
\end{eqnarray*}
If, on the other hand, $n=0$, then we have 
\begin{eqnarray*}
\int_{\mathbb R^2} \frac{|\hat u(\eta, 0)||\hat\omega(\eta,0)|}{|(\eta,0)|}d\eta &\leq & \left(\int_{\mathbb R^2} |\hat u(\eta,0)|^2d\eta\right)^{1/2}
\left(\int_{\mathbb R^2} \frac{|\hat\omega(\eta,0)|^2}{|\eta|^2}d\eta\right)^{1/2} \\
&\leq & \|u\|_{L_{\per}^2(\dom)}\left(\int_{|\eta|\leq 1}  \frac{|\hat\omega(\eta,0)|^2}{|\eta|^2}d\eta+\int_{|\eta|> 1} \frac{|\hat\omega(\eta,0)|^2}{|\eta|^2}d\eta\right)^{1/2}\\
&\leq & \|u\|_{L_{\per}^2(\dom)}\left(\int_{|\eta|\leq 1}  \frac{|\hat\omega(\eta,0)|^2}{|\eta|^2}d\eta+2\int_{|\eta|> 1} \frac{|\hat\omega(\eta,0)|^2}{1+|\eta|^2}d\eta\right)^{1/2}\\
&\leq & \|u\|_{L_{\per}^2(\dom)}\left(\int_{|\eta|\leq 1}  \frac{|\hat\omega(\eta,0)|^2}{|\eta|^2}d\eta+2\|\omega\|_{H_{\per}^{-1}(\dom)}^2\right)^{1/2}.
\end{eqnarray*}
Let $B(0;M)$ be a ball such that $\supp \omega\subset B(0;M)\times [-\pi\kappa,\pi\kappa]$ and set $\psi = \psi_M \in \mathcal C_c^\infty(\mathbb R^2)$ so that $\psi_M \equiv 1$ on $B(0;M)$. Therefore  $\omega\equiv\psi_M\omega$ and $\hat \omega (\eta,n) = (\hat \psi_M\ast \hat \omega(\cdot,n))(\eta)/(2\pi\kappa)$, where the convolution is with respect to horizontal variables. Moreover, since $\omega$ has integral zero it follows that $\hat \omega(0,0)=0$. Thus, 
\[\hat \omega(\eta, 0)=\int_0^1\frac{d}{ds} (\hat \omega (s\eta, 0))ds=\frac{\eta}{2\pi\kappa} \int_0^1((\nabla \hat \psi_M)\ast \hat \omega(\cdot,0))(s\eta)ds\]
With this notation we have  
\begin{eqnarray*}
\int_{|\eta|\leq 1} \frac{|\hat\omega(\eta,0)|^2}{|\eta|^2}d\eta&\leq &C\int_{|\eta|\leq 1} \int_0^1|((\nabla \hat \psi_M)\ast \hat \omega(\cdot,0))(s\eta)|dsd\eta\\
&=&C\int_0^1\int_{|\eta|\leq 1} |((\nabla \hat \psi_M)\ast \hat \omega(\cdot,0))(s\eta)|d\eta ds\\
&\leq &C\|\nabla \hat\psi_M\|_{L^{1}(\mathbb R^2)}\|\hat \omega \|_{L^\infty(\dom)}\leq C
\|\nabla \hat\psi_M\|_{L^{1}(\mathbb R^2)}\|\omega \|_{L_{\per}^1(\dom)}.
\end{eqnarray*}
Combining the above estimates, we obtain that
\[\|u\|_{L^2(\dom)}\leq C(\|\omega\|_{H_{\per}^{-1}(\dom)}+\|\omega\|_{L_{\per}^1(\dom)}),\]
with $C=C(M)$.
\end{proof}

\subsection{Weak solution}

\begin{definition}\label{weaksoldef}
Given $u^0\in L^2_{\per}(\dom;\mathbb R^3)$, we say that a vector field $u=u(t,x)$ is a \textbf{weak solution} of the Euler equations \eqref{eq:euler} with initial condition $u^0$ if it satisfies the following conditions:
\begin{itemize}
 \item [(i)] $u\in L^\infty(0,\infty; L^2_{\per}(\dom;\mathbb R^3))$;
 \item [(ii)]  $u$ satisfies the weak formulation, that is,
 \begin{equation}\label{weakform1}
 \int_0^\infty\int_\dom \Phi_t(t,x)\cdot u(t,x)dxdt+
 \int_0^\infty\int_\dom u(t,x)\otimes u(t,x): D\Phi (t,x)dxdt+
\int_\dom \Phi(x,0)\cdot u^0(x)dx=0,
 \end{equation}
 \begin{eqnarray}\label{weakform2}
 &&\int_0^\infty \int_\dom u(t,x)\cdot \nabla \phi(t,x)dxdt=0,
 \end{eqnarray}
for all test vector fields $\Phi\in C^\infty_{c,\per}([0,\infty)\times \dom; \mathbb R^3)$, with $\dv \Phi=0$, and all test functions $\phi\in C^\infty_{c,\per}([0,\infty)\times \dom; \mathbb R)$;
\item[(iii)] $\dv u (t, \cdot) = 0$ in the sense of distributions, for each $t \geq 0$.
\end{itemize}
\end{definition}

\section{Symmetry-reduced Vorticity Formulation}
In this section we recall the planar vorticity formulation of helical flow dynamics. Again, much of this is taken from \cite{ET09}. Let $u$ be a helically symmetric smooth solution of the Euler equations \eqref{eq:euler} with vanishing helical swirl. Let   
\begin{equation}\label{defV}
V(t,y):=(u_1(t,y,0), u_2(t,y,0)),
\end{equation}
for $y=(y_1,y_2)\in \mathbb R^2$ and $t>0$.  In view of \cref{planar}, see also Remark \ref{rem:planarization}, and \eqref{van_swirl}, it holds that, for each $x=(x_1,x_2,x_3)\in \mathbb R^3$, and $t>0$, 
\begin{equation}\label{u&V}
u(t,x)=M_{x_3/\kappa}\left(V(t,y(x)), \frac{1}{\kappa}y(x)^\perp\cdot V(t,y(x))\right), 
\end{equation}
with $y(x)=m_{x_3/\kappa}(x_1,x_2)$.

Let $\omega=(\omega_1,\omega_2,\omega_3)$ be the vorticity associated with $u$, i.e., $\omega = \curl u$.

Let us denote by
\begin{equation}\label{Omega}
\Omega(t,y):=  \omega_3(t,y,0), 
\end{equation}
for $y\in \mathbb R^2$ and $t>0$.

Recall, from Proposition \ref{prop:omega3}, that $\omega_3$ is a helical function. Thus it follows from Proposition \ref{planar}, \eqref{uph}, that \begin{equation} \label{eq:planarvort}
\omega_3(t,x_1,x_2,x_3) = \Omega (t,m_{x_3/\kappa}(x_1,x_2)).    
\end{equation}

In view of \eqref{defV}, we have that
\begin{equation}\label{Omega&V}
\Omega(t,y)=\nabla^\perp_y \cdot V(t,y).
\end{equation}

The usual path to recover velocity from vorticity is to invert an elliptic system consisting of \eqref{Omega&V} together with the divergence-free condition. Unfortunately, however, the vector field $V$ is not divergence-free. Nevertheless, from the symmetry conditions and since $u$ is divergence-free,  the following holds true (see \cite[Section 2.4]{ET09}):

\begin{equation}
\frac{\partial}{\partial y_1}\left[\frac{1}{\kappa^2}[(\kappa^2 +y_2^2)V_1(t,y)-y_1y_2V_2(t,y)]\right]+\frac{\partial}{\partial y_2}\left[\frac{1}{\kappa^2}[-y_1y_2V_1(t,y)+(\kappa^2 +y_1^2)V_2(t,y)]\right]=0.
\end{equation}

In other words,
\[\mbox{div}_y(H(y)V(t,y))=0,\]
where
\begin{equation}
H(y)=\frac{1}{\kappa^2}\left(\begin{array}{cc}
\kappa^2+y_2^2&-y_1y_2\\
-y_1y_2&\kappa^2+y_1^2
\end{array}\right).
\end{equation}

Let us denote by $\psi$ the stream function associated to the divergence-free vector field $HV$, so that 

\[\nabla_y^\perp \psi(t,y)=H(y)V(t,y).\]

Using this stream function it follows, from
$\nabla^\perp_y\cdot V(t,y)=\mbox{div}_y(K(y)\nabla_y\psi(t,y)),$
with 
\[K(y)=\frac{\kappa^2}{\kappa^2+|y|^2}H(y),\] that $\Omega=\mathcal L\psi$, where $\mathcal L:=\mbox{div}_y(K\nabla_y)$.

It was shown in \cite[Lemma 2.17]{ET09} that $\Omega$ satisfies the following symmetry-reduced system
\begin{equation}\label{vortreduced}
\left\{\begin{array}{l}
      \partial_t \Omega + \nabla^\perp \psi\cdot \nabla \Omega = 0\\
      \Omega =\mathcal L \psi.
      \end{array}
\right.
\end{equation}
For a different derivation see also \cite[(5.11a)]{LMNNT14}.

We formulate the equivalence between the Euler equations \eqref{eq:euler} and the symmetry-reduced vorticity system \eqref{vortreduced} in the following statement.

\begin{proposition} Let $(u,p)$ be a smooth helical solution of the Euler equations \eqref{eq:euler} on $[0,T]\times \mathbb R^3$ such that $u$ has vanishing helical swirl. Then, $\Omega$ defined by $\Omega(t,y) = \partial_1u_2(t,y,0)-\partial_2u_1(t,y,0)$, $(t,y)\in [0,T]\times \mathbb R^2$, is a smooth solution of the symmetry-reduced vorticity system
 \eqref{vortreduced}. Conversely, let $\Omega$ be a smooth solution of the symmetry-reduced vorticity system \eqref{vortreduced}.  Set $V(t,y)=H(y)^{-1}\nabla_y^\perp \psi(t,y)$ and let 
 $u=u(t,x)=M_{x_3/\kappa}\left(V(t,y(x)), \frac{1}{\kappa}y(x)^\perp\cdot V(t,y(x))\right)$, where $y=y(x)=m_{x_3/\kappa}(x_1,x_2)$ for each $(t,x)\in [0,T]\times\mathbb R^3$. Let also $p=p(t,x)=(-\Delta_\dom)^{-1}\dv \dv (u\otimes u)(t,x)$. Then $(u,p)$ is a smooth helical solution of the Euler equations \eqref{eq:euler}.
\end{proposition}

We omit the proof as it is standard.

\subsection{Function spaces}

The purpose of this subsection is to relate properties of helical functions and vector fields defined on the natural domain  $\dom=\mathbb R^2\times (-\pi\kappa, \pi\kappa)$ to corresponding symmetry-reduced functions and vector fields defined on $\mathbb{R}^2$. More precisely, we will need to relate norms of these functions and vector-fields relative to the Banach spaces to which they belong.

We are interested in certain rearrangement-invariant Banach spaces and we begin by recalling the basic theory, as contained in \cite[Chapters 1 and 2]{BS88}.

Given  a measure space $(\mR,\mu)$, we will denote by $\mathcal M = \mathcal M (\mR,\mu)$ the set of extended real-valued $\mu$-measurable functions on $\mR$, by $\mathcal M_0 \subset \mathcal M$ the functions which are finite  $\mu$-a.e., and by $\mathcal M^+ \subset \mathcal M$ the non-negative functions. In the absence of ambiguity we omit the subjacent measure space. In addition, whenever two  measure spaces $(\mR_1,\mu)$ and $(\mR_2,\mu)$ refer to the same measure, we omit said measure.

\begin{definition} \label{def:Banachfcnnorm}
A function $\rho: \mathcal M^+\rightarrow [0,\infty]$ is said to be a Banach function norm if it satisfies the following properties:

\begin{enumerate}[label=(N\arabic*)] 
 \item \label{N1}  $\rho(f)=0$ if and only if $f=0$ $\mu$-a.e.; $\rho(\lambda f)=\lambda \rho(f); \rho(f+g)\leq \rho(f)+\rho(g)$;
 \item \label{N2} if $0\leq g\leq f \;\mu$-a.e. then $\rho(g)\leq \rho(f)$;
 \item \label{N3} if $\{f_n\}$ is a non-decreasing sequence of non-negative functions which converges to $f$ $\mu$-a.e. then $\rho(f_n)$ converges to $\rho(f)$;
 \item \label{N4} if $E$ is a finite $\mu$-measurable set then $\rho(\chi_E)<\infty$;
 \item \label{N5} if $E$ is a finite $\mu$-measurable set then $\int_E f d\mu\leq C_E \rho(f)$, for some constant $C_E>0$ which depends only on $\rho$ and $E$.
\end{enumerate}
\end{definition}

Let $\rho$ be a Banach function norm. Let $X=X(\rho)$ be the Banach space generated by $\rho$, given by
\[X(\rho) = \{f \in \mathcal{M} :  \|f\|_X \equiv \rho(|f|)<\infty\}. \]
Let $\mathcal S$ be the set of $\mu$-simple functions on $\mR$.
Then $\mathcal S\subset X \hookrightarrow\mathcal M_0$,    (see \cite[Theorem 1.4, Theorem 1.6]{BS88}).

Let $f\in \mathcal M_0(\mR,\mu)$ and let $\mu_f=\mu_f(\lambda)$ be its  distribution function, i.e.,
$\mu_f(\lambda)=\mu(\{x\in \mR: |f(x)|>\lambda\})$,
 $\lambda \geq 0$.

We say that $f\in \mathcal M_0(\mR, \mu)$ and $g\in \mathcal M_0(\mathcal T, \nu)$ are  equimeasurable  if $\mu_f(\lambda)=\mu_g(\lambda)$ for all $\lambda\geq 0$.

\begin{definition}
Let $(\mR,\mu)$ be a $\sigma$-finite measure space. Then a Banach function norm $\rho$ is said to be rearrangement-invariant if $\rho(f)=\rho(g)$ for every pair of equimeasurable functions $f$, $g\in \mathcal M_0^+(\mR,\mu)$. In this case, the Banach space generated by $\rho$ is called a rearrangement-invariant Banach space.
\end{definition}

Examples of such spaces are $L^p$, Orlicz spaces, and Lorentz spaces. 

Let us fix, hereafter, the measure $\mu$ to be the Lebesgue measure. We will denote by $|A|$ the Lebesgue measure of a set $A$.

For each $x=(x_1,x_2,x_3)\in \dom$, we introduce the map $\planar: \dom \to \mathbb{R}^2$, defined as 
\begin{equation} \label{eq:planar}
\planar=\planar(x) \equiv m_{x_3/\kappa}(x_1,x_2),
\end{equation}
where $m$ was introduced in \eqref{defm}. Note that, if $F \in \mathcal M^+(\mathbb R^2) $ then $F\circ \planar\in \mathcal M^+(\dom)$.

\begin{lemma}\label{lemma:banach_norm} Let $\rho$ be a Banach function norm on $\dom$. Set $\tilde \rho: \mathcal M^+(\mathbb R^2)\rightarrow [0,\infty]$ to be given by $\tilde\rho(F)=\rho(F\circ \planar)$, for $F \in \mathcal M^+(\mathbb{R}^2)$. Then, $\tilde \rho$ is a Banach function norm on $\mathbb R^2$. Furthermore, if $\rho$ is rearrangement-invariant, then so is $\tilde\rho$.
\end{lemma}

\begin{proof} We will verify properties \ref{N1}--\ref{N5} in Definition \ref{def:Banachfcnnorm}.

First, it follows by construction that $\tilde{\rho}$ inherits properties \ref{N1}, \ref{N2}, \ref{N3} from $\rho$, since $\rho$ is a Banach function norm.

In order to prove conditions \ref{N4} and \ref{N5},  let $\tilde E\subset \mathbb R^2$ be a finite measurable set and let $\chi_{\tilde E}$ denote the indicator function of $\tilde E$. Observe that $\chi_{\tilde E} \circ \planar=\chi_{E}$, where $E=\{(x_1,x_2,x_3)\in \dom: (x_1,x_2)\in m_{-x_3/\kappa}(\tilde E)\}$. Note that $|E|=2\pi \kappa|\tilde E|<\infty$. Therefore, $\tilde \rho(\chi_{\tilde E})=\rho(\chi_{E})<\infty$, and hence $\tilde \rho$ satisfies \ref{N4}. Furthermore, for all $x_3\in (-\pi\kappa, \pi\kappa)$, we have that
\[\int_{\tilde E}F(y)dy=\int_{m_{-x_3/\kappa}(\tilde E)}F(m_{x_3/\kappa}(x_1,x_2))dx_1dx_2=\int_{m_{-x_3/\kappa}(\tilde E)}(F\circ \planar)(x_1,x_2,x_3)dx_1dx_2.\]
Thus,
\begin{multline*}
\int_{E}(F\circ \planar)(x)dx=\int_{-\pi\kappa}^{\pi\kappa}\int_{m_{-x_3/\kappa}(\tilde E)}(F\circ \planar)(x_1,x_2,x_3)dx_1dx_2dx_3\\=\int_{-\pi\kappa}^{\pi\kappa}\int_{\tilde E}F(y)dydx_3=2\pi\kappa \int_{\tilde E}F(y)dy.
\end{multline*}

Since $\rho$ is a Banach function norm on $\dom$ and because $E\subset \dom$ is a finite measurable set, it follows that there exists $C_{E}>0$, depending only on $\rho$ and $E$, such that
$\int_Ef(x)dx\leq C_E\rho(f)$, for all $f \in \mathcal{M}^+$. Thus,
\[\int_{\tilde E}F(y)dy=(2\pi\kappa)^{-1}\int_{E}(F\circ \planar)(x)dx\leq (2\pi\kappa)^{-1}C_E\rho(F\circ \planar)=(2\pi\kappa)^{-1}C_E\tilde \rho(F)=C_{\tilde E}\tilde \rho(F)\]
where $C_{\tilde E}=(2\pi\kappa)^{-1}C_E>0$. Clearly, $C_{\tilde E}$ depends only on $\tilde \rho$ and $\tilde E$. This proves that \ref{N5} is fulfilled.

That $\tilde \rho$ inherits the rearrangement-invariant property from $\rho$ follows immediately once we note that $|\{x\in \dom \; | \; |(F\circ \planar)(x)|>\lambda\}| = 2\pi\kappa |\{y \in \mathbb{R}^2 \; | \; |F(y)|>\lambda \}|$.
\end{proof}

\begin{lemma}\label{lemma:eqv}Let $\rho$ be a Banach function norm on $\dom$. Let $\tilde \rho: \mathcal M^+(\mathbb R^2)\rightarrow [0,\infty]$ be given by $\tilde\rho(F)=\rho(F\circ \planar)$.
Then, if $F\in X(\tilde \rho)$ then $F\circ \planar \in X(\rho)$. Conversely, if $f\in  X(\rho)$ and $f$ is helical then $F$ defined as $F(y)=f(y,0)$, for $y\in \mathbb R^2$, belongs to $X(\tilde\rho)$.
\end{lemma}
\begin{proof}
First, let us assume that $F\in X(\tilde \rho)$, i.e.,  $\tilde \rho(|F|)<\infty$. Then, from the definition of $\tilde \rho$, it follows immediately that $F \circ \planar \in X(\rho)$.

Conversely, suppose $f\in  X(\rho)$ and $f$ is helical. By \cref{planar}, and, especially, Remark \ref{rem:planarization}, we have $f(x)=f(m_{x_3/\kappa}(x_1,x_2),0)$, for all  $x=(x_1,x_2,x_3)\in \dom$. On the other hand, from the definition of $F$ we find $f=F\circ \planar$ and, consequently, $\tilde\rho(|F|)=\rho(|F\circ \planar|) = 
\rho(|f|)<\infty.$
\end{proof}

In what follows we are interested in special cases of Banach function norms, which we list below.

\begin{examples}\label{examples}
 \begin{enumerate}
 \item[]
  \item[\rm{(i)}] Fix $1\leq p<\infty$. Let   $\rho_p(f):= \|f\|_{L^p(\dom)}$, $f \in \mathcal M^+( \dom, dx )$, so that $X(\rho_p)=L^p(\dom, dx)$. Then the corresponding symmetry-reduced norm, $\tilde{\rho_p}$, defined in Lemma \ref{lemma:banach_norm}, gives rise to $X(\tilde \rho_p)= L^p(\mathbb R^2, (2\pi\kappa)dx)$.
  \item[\rm{(ii)}] Fix $\alpha\geq 0$ and let $\rho_\alpha(f) := \inf\left\{\lambda>0: A(\lambda^{-1}f)\leq 1\right\}$, where $A(f)=\int_{\dom}f(x)(log^+(f(x)))^\alpha dx$, $f \in \mathcal M^+(\dom, dx)$. Then $\rho_\alpha$ generates the Orlicz space  $X(\rho_\alpha)=L(log L)^\alpha(\dom, dx)$. The symmetry-reduced space is $X(\tilde \rho_\alpha)= \;$ $L(log L)^\alpha(\mathbb R^2, (2\pi\kappa)dx)$. 
\item[\rm{(iii)}] Fix $1\leq p$, $q< \infty$. Let $\rho_{(p,q)}: \mathcal M^+(\dom ,  dx)\rightarrow [0,\infty]$ be given by
\[\rho_{(p,q)}(f):=\left(\int_0^\infty\left|s^{-1/p'}\int_0^sf^{*}(\tau)d\tau\right|^q\frac{ds}{s}\right)^{1/q}, \mbox{ for }f\in \mathcal M^+(\dom , dx),\]
where 
$f^{*}(\tau)=\inf\{\lambda \in \mathbb R^+: \mu_f(\lambda)\leq \tau\}$ and $\mu_f$ is the distribution function of $f$. Then, $X(\rho_{(p,q)})$ is the function space known as the modified Lorentz space $L^{(p,q)}(\dom , dx)$, see \cite{LLT00}. Furthermore, $X(\tilde{\rho}_{(p,q)}) = L^{(p,q)}(\mathbb R^2, 2\pi\kappa dx)$. 

 \end{enumerate}

\end{examples}

\subsection{Symmetry reduction and function spaces}

\begin{lemma} \label{lemma:FctnSpaceDictionary}
    We have the following relations between $H^1$, respectively $H^{-1}$, on $\mathbb{R}^2$ and on $\mathbb{R}^3$, periodic in the third variable, with period $2\pi\kappa$.
\begin{enumerate} 
    \item[\rm{(a)}]    Let $\Phi\in H^1(\mathbb R^2)$ and set $\phi(x):=\Phi(x_H)$, for all $x=(x_H, x_3)\in \dom$. Then, $\phi\in H_{\per}^1(\dom)$ and
 \[\|\phi\|_{H^1(\dom)}\leq (2\pi\kappa)^{1/2}\|\Phi\|_{H^1(\mathbb R^2)}.\]
 
    \item[\rm{(b)}]   Let $\phi\in H_{\per}^1(\dom)$ and set $\Phi(y):=\int_{-\pi\kappa}^{\pi\kappa}\phi(m_{-x_3/\kappa}y,x_3)dx_3$, for $y\in \mathbb R^2$. Then, $\Phi\in H^1(\mathbb R^2)$ and
 \[\|\Phi\|_{H^1(\mathbb R^2)}\leq (2\pi\kappa)^{1/2}\|\phi\|_{H^1(\dom)}.\]
 
    \item[\rm{(c)}]  Let  $f\in H_{\per}^{-1}(\dom)$ and let $F: H^1(\mathbb R^2)\rightarrow \mathbb R$ be given by
\begin{equation*}\label{functional_def_F}
    \langle F,\Phi\rangle=\langle f,\phi\rangle, \mbox{ for all }\Phi\in H^1(\mathbb R^2),
\end{equation*}
where $\phi(x)=\Phi(x_H),$ for all $x=(x_H, x_3)\in \dom.$
Then,  $F\in H^{-1}(\mathbb R^2)$ and
\begin{equation}\label{est_H-1_1}
 \|F\|_{H^{-1}(\mathbb R^2)}\leq (2\pi\kappa)^{1/2}\|f\|_{H^{-1}(\dom)}.
\end{equation}

    \item[\rm{(d)}]   Let $F\in H^{-1}(\mathbb R^2)$ and let $f: H^1_{\per}(\dom)\rightarrow \mathbb R$ defined by
\begin{equation*}\label{functional_def_f}
\langle f,\phi\rangle=\left\langle F,\Phi\right\rangle, \mbox{ for all }\phi\in H_{\per}^1(\dom),
\end{equation*}
where $\Phi(y)= \int_{-\pi\kappa}^{\pi\kappa}\phi(m_{-x_3/\kappa}y,x_3)dx_3,$ for all $y\in \mathbb R^2$.

Then, $f\in H_{\per}^{-1}(\dom)$ and
\begin{equation}\label{est_H-1_2}
 \|f\|_{H^{-1}(\dom)}\leq (2\pi\kappa)^{1/2}\|F\|_{H^{-1}(\mathbb R^2)}.
\end{equation}
\end{enumerate}
    
\end{lemma}

The proof of this lemma is straightforward.

The following lemma provides a characterization of the elements of $H^{-1}_{\loc,\per}(\dom)$.

\begin{lemma}\label{lemma:charac_H-1} It holds that  $f\in H_{\loc,\per}^{-1}(\dom)$ if and only if $\phi f\in H^{-1}(\dom)$, with $\phi(x)=\psi(x_H)$, $x=(x_H,x_3)\in \dom$, for all  radial functions $\psi \in \mathcal C^\infty_c(\mathbb R^2)$.
\end{lemma}
\begin{proof}

First, assume that $f\in H_{\loc,\per}^{-1}(\dom)$ and let $\psi \in \mathcal C^\infty_c(\mathbb R^2)$ be an arbitrary radial function. Let $\phi$ be given by $\phi(x)=\psi(x_H),$ $x=(x_H, x_3)\in \dom$. It is clear that  $\phi \in \mathcal C_{c,\per}^\infty(\dom)$. Then,  $\phi f\in H_{\per}^{-1}(\dom)$.

For the converse, let $V\subset \dom$ be a precompact open set. Then, there exists $R>0$ such that $\overline{V}\subset B(0;R)\times (-\pi\kappa,\pi\kappa)$. Let $\psi=\chi_{B(0;R+1)}\ast \eta$, where $\eta$ is the normalized Gaussian function in $\mathbb R^2$. In particular, $\eta$ is a radial function, and so is $\psi$. Furthermore, $\psi\in C_c^\infty(\mathbb R^2)$ and $\psi=1$ on $B(0;R)$.
Thus, $\phi$ defined by $\phi(x)=\psi(x_H),$ $x=(x_H, x_3)\in \dom$ belongs to $\mathcal C^\infty_{c,\per}(\dom)$ and is equal to $1$ on $B(0;R)\times (-\pi\kappa,\pi\kappa)$.
Therefore, $\phi f\in H_{\per}^{-1}(\dom)$, where $\phi(x)=\psi(x_H)$, $x=(x_H, x_3)\in \dom$, and $\phi f=f$ on $B(0;R)\times (-\pi\kappa, \pi\kappa)$. Since $V\subset B(0;R)\times (-\pi\kappa, \pi\kappa)$, then $\phi f=f$ on $V\times (-\pi\kappa, \pi\kappa)$, which  proves that $f\in H_{\loc,\per}^{-1}(\dom)$.
\end{proof}

\begin{lemma}[Local version]\label{lemma:local_H-1}
Let $F\in H_{\loc}^{-1}(\mathbb R^2)\cap L^1_{\loc}(\mathbb R^2)$ and $f(x)=F(m_{x_3/\kappa}x_H)$ for a.e. $x=(x_H,x_3)\in \dom$. Then, $f\in H_{\loc,\per}^{-1}(\dom)\cap L^1_{\loc,\per}(\dom)$ and
\begin{equation}\label{est_H-1_local}
 \|\phi f\|_{H^{-1}_{\per}(\dom)}\leq (2\pi\kappa)^{1/2}\|\psi F\|_{H^{-1}(\mathbb R^2)},
\end{equation}
for all  $\phi(x)=\psi(x_H)$,  $x=(x_H,x_3)\in \dom$, with $\psi\in \mathcal C^{\infty}_c(\mathbb R^2)$ a radial function.
\end{lemma}
\begin{proof}
Using the characterization of $H^{-1}_{\loc}(\mathbb R^2)$ we have that, in particular, for all radial functions $\psi\in \mathcal C^{\infty}_c(\mathbb R^2)$, $\psi F\in H^{-1}(\mathbb R^2)\cap L^1(\mathbb R^2)$. Also, $(\phi f)(x)=\psi(x_H) F(m_{x_3/\kappa}x_H)=(\psi F)(m_{x_3/\kappa}x_H)$, for a.e. $x=(x_H, x_3)\in \dom$.  Thus it follows directly from \cref{lemma:FctnSpaceDictionary} (d) that $\phi f\in H_{\per}^{-1}(\dom)\cap L^1_{\per}(\dom)$, and that estimate \eqref{est_H-1_local} holds true. Hence, by \cref{lemma:charac_H-1}, $f\in H_{\loc,\per}^{-1}(\dom)\cap L^1_{\loc}(\dom)$.
\end{proof}

\begin{lemma}\label{lemma:precompct_2_3}
Let $\{\Omega_n\}\subset L^1_{\loc}(\mathbb R^2)$ be a sequence which is precompact in $H_{\loc}^{-1}(\mathbb R^2)$. Then, the sequence $\{\omega^n_3\}$, given by $\omega^n_3(x)=\Omega_n(m_{x_3/\kappa}x_H)$  for all $x=(x_H,x_3)\in \dom$, is precompact in $H_{\loc,\per}^{-1}(\dom)$. Furthermore, the sequence $\{\omega_n\}$, given by $\omega_n(x)=\xi(x)\omega^n_3(x)$, for all $x\in \dom$, is precompact in $H_{\loc,\per}^{-1}(\dom)$.
\end{lemma}
\begin{proof} Let $\psi\in C^{\infty}_c(\mathbb R^2)$ be an arbitrary radial function. Then,  there exists a subsequence $\{\Omega_{n_k}\}_k$ such that $\{\psi\Omega_{n_k}\}_k$ is convergent in $H^{-1}(\mathbb R^2)$ and therefore Cauchy. By \cref{lemma:local_H-1} we have, if $\phi(x_H,x_3)=\psi(x_H)$ for all $(x_H,x_3)\in \dom$, that 
\[\|\phi (\omega_3^{n_k}-\omega^{n_l}_3)\|_{H^{-1}(\dom)}\leq (2\pi\kappa)^{1/2}\|\psi (\Omega_{n_k}-\Omega_{n_l})\|_{H^{-1}(\mathbb R^2)}.\]
Therefore, $\{\phi \omega_3^{n_k}\}_k$ is Cauchy in $H_{\per}^{-1}(\dom)$, hence  $\{\omega_3^{n}\}_n$ is precompact in $H_{\loc,\per}^{-1}(\dom)$.

For the last statement, observe that, because $\{\omega_3^n\}_n$ is precompact in $H^{-1}_{\loc,\per}(\dom)$, and since, for all $\phi \in \mathcal C^\infty_{c,\per}(\dom)$, we have that $\phi\xi\in \mathcal C^\infty_{c,\per}(\dom)$, it follows that 
$\{\phi\xi\omega_3^n\}_n$ is precompact in $H_{\per}^{-1}(\dom)$. This establishes the precompactness of $\{\omega_n\}_n$ in $H_{\loc,\per}^{-1}(\dom)$ .
\end{proof}

\section{Main Theorem}

In this section, we show that there exists a weak solution to the Euler equations with  helically symmetric initial velocity in $L_{\per}^2(\dom;\mathbb R^3)$, without swirl, and such that the associated initial vorticity is compactly supported and belongs to an admissible space (see Definition \ref{def:admisspace} for the definition of admissible spaces).

The idea of the proof of \cref{thm:mainthm} is to consider a sequence of smooth approximations of the initial data together with the corresponding sequence of  exact smooth solutions of the symmetry-reduced vorticity system \eqref{vortreduced}, defined on $\mathbb R^2$. We then use an adaptation of \cite[Theorem 1.1]{LLT00} to pass to the limit in the weak formulation. 

Let us start with some basic definitions, adapted to our setting, following \cite{LLT00}.   

\begin{definition}[Approximate Euler solutions] \label{def:approxsolseq} We say that a sequence of smooth velocity fields $\{u_n\}_n$, uniformly bounded in $L^\infty([0,T]; L^2_{\loc}(\dom, \mathbb R^3))$, is an approximate solution sequence of the incompressible Euler equations \eqref{eq:euler} with helical symmetry if it satisfies the following conditions:
\begin{itemize}
 \item [C1.]  The sequence $\{u_n\}$ is uniformly bounded in $Lip((0,T); H_{\loc}^{-L}(\dom))$, for some $L > 1$.
 \item [C2.] Each $u_n$ is a helical vector field, for all $n\in\mathbb N$.
 \item [C3.] Each $u_n$ is a weak solution of the Euler equations \eqref{eq:euler} in the sense of \cref{weaksoldef} with initial data $u_n(\cdot,0)$.
\end{itemize}
\end{definition}

\begin{definition}[$H^{-1}$-stability] We say that a sequence $\{u_n\}$ is $H^{-1}(\dom)$-stable if $\{\omega_n=\curl u_n\}$ is precompact in $C((0,T); H_{\loc,\per}^{-1}(\dom))$.
\end{definition}

The following result is an adaptation of \cite[Theorem 1.1]{LLT00} to the periodic setting.

\begin{proposition} \label{thm: H-1-stable} Let $\{u_n\}$ be an approximate solution sequence of the incompressible Euler equations \eqref{eq:euler} with helical symmetry and let $u^0$ be the weak limit of $\{u_n(0,\cdot)\}_n$ in $L^2_{\loc}(\dom, \mathbb R^3)$. If $\{u_n\}$ is $H^{-1}$-stable then there exists a subsequence which converges strongly to a weak solution $u\in L^\infty([0,T]; L^2_{\loc}(\dom;\mathbb R^3))$ of the Euler equations \eqref{eq:euler} with initial condition $u^0$, in the sense of \cref{weaksoldef}.
\end{proposition}

The proof of Proposition \ref{thm: H-1-stable} uses the time-dependent version of the div-curl lemma contained in \cite[Lemma 1.1]{LLT00} in the same way as the proof of \cite[Theorem 1.1]{LLT00}. We thus omit the details. 

\medskip

As defined in \cite{LLT00}, the localized version of a rearrangement-invariant space $X$, namely $X_{\loc}$, is the Fréchet space generated by the family of seminorms $\|f\|_k:=\|\chi_{B_k(0)}f\|_X$. 

\medskip

\begin{definition} \label{def:admisspace}
    Let $\rho$ be a rearrangement-invariant  Banach function norm on $\dom$ and let $\tilde \rho$ be the Banach function norm on $\mathbb{R}^2$ given by \cref{lemma:banach_norm}.
Let $\pspace \equiv \pspace(\rho)$ be the rearrangement-invariant Banach space generated by $\rho$. We call $\pspace $ an admissible space if, for  the corresponding Banach space $\pspace(\tilde\rho)$, generated by $\tilde \rho$, it holds that $\pspace(\tilde\rho)_{\loc}$ is precompact in $H^{-1}_{\loc} (\mathbb R^2)$.  If $\pspace$ is admissible then we denote $\pspace(\tilde\rho)$ by $\tilde\pspace$.
\end{definition}

\begin{remark} \label{rem:Exples_admiss} Examples of admissible spaces $\pspace $ are: $L^p(\dom)$, $p>1$, the Orlicz spaces $L(Log L)^{\alpha} (\dom)$, $\alpha>1/2$, and the modified Lorentz spaces $L^{(1,p)} (\dom)$, $1\leq p<2$. If $\pspace$ is $L^p(\dom)$, $p>1$, $L(Log L)^{\alpha} (\dom)$, $\alpha>1/2$ or $L^{(1,p)} (\dom)$, $1\leq p<2$ then $\tilde{\pspace}$ is $L^p(\mathbb{R}^2)$, $p>1$, $L(Log L)^{\alpha} (\mathbb{R}^2)$, $\alpha>1/2$ or $L^{(1,p)} (\mathbb{R}^2)$, $1\leq p<2$, respectively. That $L^p_{\loc}(\mathbb{R}^2)$, $p>1$, is precompact in $H^{-1}_{\loc} (\mathbb R^2)$, is well-known and follows from the Sobolev imbedding theorems. The case of the Orlicz spaces $L(Log L)^{\alpha} (\mathbb{R}^2)$, $\alpha>1/2$, was treated in \cite[Theorem 2.2]{LLT00}, and that of the modified Lorentz spaces $L^{(1,p)} (\mathbb{R}^2)$, $1\leq p<2$, is a consequence of \cite[Lemma 2.1]{LLT00}.
\end{remark}

Next we list some hypotheses which will be used in our main theorem.

\begin{assump}
\noindent 
    \begin{enumerate}[label=\rm{(A\arabic*)}]
    \item \label{A1}  $\pspace $ is an admissible space in the sense of Definition \ref{def:admisspace};
    \item \label{A2} $\pspace$ is continuously embedded in $L^1(\dom)$;
    \item \label{A3} the set $\mathcal C^0_{c}(\mathbb{R}^2)$ is dense in $\tilde{\pspace}_{\loc}$.
    \end{enumerate}
\end{assump}

\begin{remark} \label{rem:XcontH-1}
Note that, assuming \ref{A1}, since $\tilde{\pspace}_{\loc}$ is compactly embedded in $H^{-1}_{\loc}(\mathbb{R}^2)$, it follows that
$\tilde{\pspace}_{c}$ is continuously embedded  in $H^{-1}(\mathbb{R}^2)$. By construction it follows that $\pspace_c$ is continuously 
embedded in $H^{-1}(\dom)$.
\end{remark}

\begin{theorem} \label{thm:mainthm}
Let $\rho$ be a rearrangement invariant Banach function norm on $\dom$ and $\pspace=\pspace(\rho)$. 
Assume $\pspace$ satisfies  \ref{A1},\ref{A2} and \ref{A3}. Let $u^0\in L_{\per}^2(\dom;\mathbb R^3)$ be a helical vector field with vanishing swirl such that $\omega_3^0=\partial_1u_2^0-\partial_2u_1^0$ belongs to $\pspace$. Suppose, additionally, that $\omega_3^0$ is compactly supported. Then there exists a weak solution $u\in L^\infty(0,\infty; L^2_{\per}(\dom; \mathbb R^3))$ of the Euler equations \eqref{eq:euler}, with initial data $u^0$, in the sense of \cref{weaksoldef}.
\end{theorem}

\begin{proof} We will construct an approximate solution sequence $\{u_n\}$ as in Definition \ref{def:approxsolseq}, with helical symmetry and such that $u^0$ is the strong limit of $\{u_n(0,\cdot)\}_n$ in $L^2 (\dom, \mathbb R^3)$, which is $H^{-1}$-stable.

\medskip

\underline{Step 1:} Obtain a sequence of smooth, helical functions which approximate $\omega_3^0$ in $\pspace$ and with support contained in the same compact subset of $\dom$.

\medskip

Set $\Omega^0 = \Omega^0(y)=\omega_3^0(y,0)$. As $\omega_3^0$ is compactly supported, there exists $M > 0$ such that the open disk in $\mathbb{R}^2$, $B(0;M)$, centered at the origin and with radius $M$, contains the support of $\Omega^0$. As $\omega_3^0 \in \pspace$ and $\omega_3^0$ is helical it follows that $\Omega^0 \in \tilde\pspace$. We may thus use hypothesis \ref{A3} to find a sequence of continuous functions $\{\Omega^0_n\}$, supported in $B(0;M)$, such that $\Omega^0_n \to \Omega^0$ strongly in $\tilde\pspace$. By approximation in the space of continuous functions we may assume, without loss of generality, that $\Omega^0_n \in C^\infty_c(\mathbb{R}^2)$. 

Recall the map $\planar$ introduced in \eqref{eq:planar} and notice that $\Omega^0_n\circ \planar$ is helical. Also, since $\Omega^0_n \to \Omega^0$ in $\tilde\pspace$ we have $\Omega^0_n \circ \planar \to \Omega^0 \circ \planar$ in $\pspace$. But $\omega_3^0$ helical implies that $\Omega^0\circ\planar = \omega_3^0$. Set $\omega_{3,n}^0 = \Omega^0_n \circ \planar$. We have shown that $\omega_{3,n}^0 \to \omega_3^0$ strongly in $\pspace$, with $\omega_{3,n}^0$ smooth. By construction the support of $\omega_{3,n}^0$ is contained in the cylinder $\overline{B(0;M)} \times [-\pi \kappa, \pi \kappa]$.

\medskip

\underline{Step 2:} Obtain a sequence of smooth vector fields $u_n^0 \in L^2_{\per}(\dom;\mathbb{R}^3)$ which are helical, have vanishing helical swirl and whose curl is $\omega_{3,n}^0 \xi / \kappa$.

\medskip

We will use the Biot-Savart law for helical vector fields from \cite[Proposition 3.6]{BLL15}, 
\[u(x)=\int_{\dom}\mathcal{K}(x-y)\times \curl u(y) \, dy,\]
with kernel $\mathcal{K}$ given in \cite[Definition 3.2]{BLL15}. We write this operator as $u = \mathbb{K} [\curl u]$.

As $\curl u^0 = \omega_3^0 \xi / \kappa$ it follows that $u^0 = \mathbb{K} [ \omega_3^0 \xi / \kappa] $. By hypothesis $u^0 \in L^2_{\per}(\dom)$ so that, as noted in Lemma \ref{lemma:L2velocity_zero_mean} of the Appendix, $\omega_3^0$ has vanishing integral over $\dom$.

From \ref{A2} we have that the integrals of $\omega_{3,n}^0$ tend to zero. Subtracting an appropriate, smooth, helically symmetric, compactly supported, element of $\pspace$ we may thus assume, without loss of generality, that $\int_{\dom} \omega^0_{3,n} =0$.

Set 
\begin{equation}
    u_n^0 = u_n^0(x)=\mathbb{K} \left[ \omega_{3,n}^0 \frac{\xi}{\kappa} \right].
\end{equation}

As $\omega_{3,n}^0$ has integral zero it follows from Lemma \ref{lem:w3intzeroWintzero} that $\omega_{3,n}^0 \xi / \kappa$ also has vanishing integral. Hence by  \cite[Corollary 3.5]{BLL15} we find $u_n^0 \in L^2(\dom)$. Furthermore, may use \cite[Proposition 3.9]{BLL15} to conclude that $u_n^0$ is a helical vector field with vanishing helical swirl. By \cite[Proposition 3.6]{BLL15} we obtain that $u_n^0$ is smooth and $\curl u_n^0 = \omega_{3,n}^0 \xi / \kappa$.

\medskip

\underline{Step 3:} $u_n^0$ converges to $u^0$ strongly in $L^2(\dom)$.

\medskip

In view of \cref{lemma:L2_u_estimate} and since the supports of $\omega_n^0=\omega_{3,n}^0\xi/\kappa$, $\omega^0 = \omega_3^0 \xi/\kappa$, are all contained in $B(0;M)\times [-\pi \kappa,\pi \kappa]$, we have that
\begin{eqnarray*}
\|u^0_n - u^0\|_{L^2(\dom)}\leq C(\|\omega_n^0 - \omega^0\|_{H_{\per}^{-1}(\dom)}+\|\omega_n^0-\omega^0\|_{L_{\per}^1(\dom)})
\end{eqnarray*}
with $C$ depending only on $M$.
Also, since $\xi\in C^\infty(\dom)$, we have
\[\|\omega_n^0 - \omega^0\|_{H_{\per}^{-1}(\dom)}\leq C\|\omega_{3,n}^0 - \omega_3^0\|_{H_{\per}^{-1}(\dom)}.\]
\\
Recall that $\omega_3^0 = \Omega_0 \circ \planar$, $\omega_{3,n}^0 = \Omega^0_n \circ \planar$. Hence, by \cref{lemma:FctnSpaceDictionary}, item (d), we obtain
\[\|\omega_n^0 - \omega^0\|_{H_{\per}^{-1}(\dom)}\leq C\|\Omega_{n}^0 - \Omega^0\|_{H_{\per}^{-1}(\mathbb R^2)}.\]
As  $\Omega^0_n\to \Omega^0$ strongly in $\tilde \pspace$, and $\Omega^0_n$ has a uniform compact support, it follows that  
\[\|\omega_n^0 - \omega_0\|_{H_{\per}^{-1}(\dom)}\to 0 \qquad \text{ as } n \to \infty,\]
see Remark \ref{rem:XcontH-1}. Similarly, using assumption \ref{A2} we find
\[\|\omega_n^0 - \omega_0\|_{L^1_{\per}(\dom)}\to 0 \qquad \text{ as } n \to \infty.\]
Hence $u_n^0$ converges to $u^0$ strongly in $L^2(\dom)$.

\underline{Step 4:} Obtain an approximate solution sequence with initial data $u_n^0$, global in time.

\medskip

As  $u_n^0$ is smooth and square-integrable, there exists a local smooth solution $u_n$ of the Euler equations \eqref{eq:euler} with  initial data $u_n(0,\cdot)=u^0_n$. The helical symmetry is respected by the flow, hence it follows by uniqueness that $u_n$ is helically symmetric. In addition, since the swirl is constant along the flow, we have that $u_n \cdot \xi = 0$. Thus the corresponding vorticity is given by $\omega_n = \omega_{3,n} \xi/\kappa$, with $\omega_{3,n}$ satisfying \eqref{vortw3}. Therefore $\|\omega_n\|_{L^\infty} = \|\omega_n^0\|_{L^\infty}< C$ and, hence, global existence follows from the Beale-Kato-Majda criterion, see \cite{Bertozzi-Majda2000}.

\medskip

\underline{Step 5:} Show that $\{u_n\}$ is $H^{-1}$-stable.

Since $\|u_n(t,\cdot)\|_{L^2(\dom)}=\|u_n^{0}\|_{L^2(\dom)}\leq C$, for all  $t>0$, we find $\{u_n\}$ is uniformly bounded in $L^\infty(0,\infty; L_{\per}^2(\dom;\mathbb R^3))$. Then, by standard arguments (see Appendix,  \cref{lemma1_app}), it follows from equation \eqref{eq:euler} that $\{u_n\}$ is uniformly bounded in $\mathnormal{Lip}(0,\infty; H^{-L}(\dom;\mathbb R^3))$, for some $L>5/2$.  Set \[V_n(t,y)= ((u_n)_1(t,y,0), (u_n)_2(t,y,0)).\] It follows that $\{V_n\}$ is uniformly bounded in $L^\infty(0,\infty; L^2(\mathbb R^2))\cap \mathnormal{Lip}(0,\infty; H^{-L}(\mathbb R^2;\mathbb R^2))$, for some $L>5/2$ (see Appendix, \cref{lemma2_app}).

Define $\Omega_n(t,y):=\nabla^\perp \cdot V_n(t,y)$, for $(t,y)\in [0,\infty)\times \mathbb R^2$ and $\psi_n$ such that $\nabla^\perp \psi_n(t,y)= H(y)V_n(t,y)$, for $(t,y)\in [0,\infty)\times  \mathbb R^2$. In particular, we have that $\mathcal L\psi_n=\Omega_n$. It is clear that $(\Omega_n,\psi_n)$ satisfies the reduced system \eqref{vortreduced}.

Let $Y_n=Y_n(t,y)$ be the Lagrangian map associated with $\nabla^\perp \psi_n$, that is,
\begin{equation}\left\{\begin{array}{l}
          \frac{d}{dt}Y_n=\nabla^\perp \psi_n(t,Y_n(t,y))\\
          Y_n(0,y)=y.
         \end{array}\right.
\end{equation}
Since $\Omega_n$ is a solution of \eqref{vortreduced} we have
\begin{equation}\label{omegaconstant}
\Omega_n(t,Y_n(t,y))=\Omega^0_n(y),
\end{equation}
for all $y \in \mathbb R^2$ and for all $t\in [0,\infty)$.

Recall that $\Omega_0(y)=\omega_3^0(y,0)$, for all $y\in \mathbb R^2$ and that $\Omega_0\in \tilde \pspace$, where $\tilde\pspace=\pspace(\tilde\rho)$. Since, by Lemma \ref{lemma:banach_norm}, $\tilde \pspace $ is a rearrangement-invariant space we find, in view of \eqref{omegaconstant},  that $\|\Omega_{n}(t,\cdot)\|_{\tilde \pspace}=\|\Omega^0_{n}\|_{\tilde\pspace}$ and, since $\Omega^0_n \to \Omega^0$ in $\tilde{\pspace}$, $\{\Omega_n^0\}$ is uniformly bounded in $\tilde{\mathbb X}.$ Hence, 
$\{\Omega_n\}_n$ is uniformly bounded in $L^\infty((0,T);\tilde{\mathbb X})$. 

As $\Omega_n=\nabla^\perp\cdot V_n$, with  $\{V_n\}_n$ uniformly bounded in $ \mathnormal{Lip}([0,T]; H_{\loc}^{-L}(\mathbb R^2;\mathbb R^2))$, we obtain that $\{\Omega_n\}_n$ is uniformly bounded in $ \mathnormal{Lip}([0,T]; H_{\loc}^{-L-1}(\mathbb R^2;\mathbb R^2))$. Furthermore, by \ref{A1}, $\tilde{\pspace}_{\loc}$ is  precompact in $H_{\loc}^{-1}(\mathbb R^2)$ which in turn is continuously embedded in $H_{\loc}^{-L-1}(\mathbb R^2)$. We use the  Aubin-Lions lemma, see \cite[Theorem II.5.16]{Boyer-Fabrie2010}, to conclude that 
$\{\Omega_n\}_n$ is precompact in $C([0,T];H^{-1}_{\loc}(\mathbb R^2))$. Hence, by \cref{lemma:precompct_2_3}, $\{\omega_n\}$ is precompact in $C([0,T];H^{-1}_{\loc,\per}(\dom))$, so that $\{u_n\}$ is $H^{-1}(\dom)$-stable. 

The proof is concluded by using \cref{thm: H-1-stable} to obtain the existence of a weak solution $u\in L^\infty(0,\infty; L^2(\dom; \mathbb R^3))$ of \eqref{eq:euler} in the sense of \cref{weaksoldef}.
\end{proof}

\begin{cor} \label{cor:Orlicz_case}
Fix $\alpha \geq 1/2$. Let $u^0 \in L^2_{\per}(\dom)$ be such that $\omega^0_3 \in L(\log L)^{\alpha}_{c,\per}(\dom)$. Then there exists a weak solution $u\in L^\infty(0,\infty; L^2_{\per}(\dom; \mathbb R^3))$ of \eqref{eq:euler}, with initial data $u^0$, in the sense of \cref{weaksoldef}.
\end{cor}

\begin{proof}
    The result follows immediately from \cref{thm:mainthm} since, for $\alpha > 1/2$, $L(\log L)^{\alpha}_{c,\per}(\dom)$ is an admissible space, see \cref{rem:Exples_admiss}, whereas the critical case $\alpha = 1/2$ is treated as in the proof of \cite[Theorem 2.2]{LLT00}. Thus $L(\log L)^{\alpha}_{c,\per}(\dom)$ satisfies assumption \ref{A1}; it clearly also satisfies \ref{A2} and \ref{A3}.
\end{proof}

\begin{cor} \label{cor:modLorenz_case}
Fix $1 \leq p \leq 2$. Let $u^0 \in L^2_{\per}(\dom)$ be such that $\omega^0_3 \in L_{c,\per}^{(1,p)}(\dom)$. Then there exists a weak solution $u\in L^\infty(0,\infty; L^2_{\per}(\dom; \mathbb R^3))$ of \eqref{eq:euler}, with initial data $u^0$, in the sense of \cref{weaksoldef}.
\end{cor}

\begin{proof}
As noted in \cref{rem:Exples_admiss}, if $1\leq p < 2$ then $L_{c,\per}^{(1,p)}(\dom)$ is an admissible space, see also \cite[Theorem 2.3]{LLT00}. Hence, as in the case of Orlicz spaces, the result for $1\leq p < 2$ is an immediate consequence of \cref{thm:mainthm}. The critical case $p=2$ is more delicate but it can be treated as in \cite[Theorem 2.4]{LLT00}. 

Again, it is easy to see that \ref{A2} and \ref{A3} hold true.
\end{proof}

\section*{Acknowledgments}
ACB received support from FAPESP under the grant 2019/02512-5. MCLF was supported in part by CNPq through grant 304990/2022-1. HJNL was partially supported by CNPq through grant 305309/2022-6 and by FAPERJ through grant E-26/200.273/2026. This research was supported in part by the CNPq Universal Project 408751/2023-1.

\appendix 

\section{Auxiliary results} \label{comments}

\begin{lemma}\label{lemma:L2velocity_zero_mean}
Let $\pspace \equiv \pspace (\dom)$ and assume that $C^\infty_{c,\per}(\dom)$ is dense in $\pspace_{\loc}$. Let $u\in L_{\per}^2(\dom)$ be divergence-free, helical, with vanishing helical swirl. Suppose that $\omega_3=\partial_1u_2-\partial_2u_1 \in \pspace$ is compactly supported. Then, $\int_{\dom} \omega_3(x)dx=0$.
\end{lemma}
\begin{proof}
By approximation it is enough to assume $u$ is smooth. Suppose by contradiction that $\int_{\dom} \omega_3(x)dx = A \neq 0$. Fix $\varphi \in C^\infty_c(\mathbb{R}_+)$, $\varphi \geq 0$, such that $\int_0^{+\infty} r\varphi(r) dr = A/(4\pi^2 \kappa)$. Set $\phi(x_H,x_3)=\varphi(|x_H|)$, so that $\int_{\dom} \phi(x) dx = A$. Decompose $\omega_3 = w_3 + \phi$, so that $\int_\dom w_3 dx = 0$. Consider the vector field 
\[\bar{u}=\bar{u}(x)= \left( \frac{x_H^\perp}{|x_H|^2} , \frac{1}{\kappa} \right)\int_0^{|x_H|} r \varphi(r) dr  .\] Notice that $\bar{u}$ is a helical vector field such that $\dv \bar{u} = 0$ and $\bar{u}\cdot \xi = 0$, and its curl is $\curl \bar{u} = \varphi(|x_H|)\,\xi / \kappa$. Let $U = \mathbb{K}[w_3 \xi/\kappa]$. We claim that $u = U + \bar{u}$. Indeed, $\dv (U+\bar{u})=0$ and $\curl (U + \bar{u}) = (w_3 + \phi) \, \xi / \kappa$. The claim follows by uniqueness. Now, as $w_3$ has vanishing integral it follows that $U \in L^2_\per (\dom)$. As $u \in L^2_\per (\dom)$ we should have $\bar{u} \in L^2_\per(\dom)$, which is clearly false.  
\end{proof}

\begin{lemma}\label{lemma1_app} Let $\{u_n\}$ be a sequence of global smooth solutions of the Euler equations with initial data $u_n^{0}\in C^\infty_{c,\per}(\dom;\mathbb R^3)$ such that $\|u^0_n\|_{L^2}\leq M$. Then, $\{u_n\}$ is uniformly bounded in $\mathnormal{Lip}(0,\infty; H_{\loc}^{-L}(\dom;\mathbb R^3))$, for any $L>5/2$.
\end{lemma}
\begin{proof} 
We use the embedding $L^1_{\loc} \hookrightarrow H^{-L+1}_{\loc}$ for $L-1>3/2$, which follows by duality from the Sobolev embedding theorem.

From the conservation of energy we have $\|u_n\|_{L^\infty(0,\infty;L^2)}\leq M$. As $u_n$ is a solution of the Euler equations we find
 \[\|\partial_tu_n\|_{H^{-L}_{\loc}}=\|\mathbb P[\dv (u_n\otimes u_n)]\|_{H^{-L}_{\loc}}\leq \|\dv (u_n\otimes u_n)\|_{H^{-L}_{\loc}}\leq \|u_n\otimes u_n\|_{H^{-L+1}_{\loc}}\]
 \[\leq C\|u_n\otimes u_n\|_{L^1_{\loc}}= C \|u_n\|^2_{L^2}\leq CM^2.\]
This concludes the proof. 
\end{proof}

 \begin{cor}  Under the same hypothesis as the last lemma, $\{\nabla^\perp\psi_n\}$ is uniformly bounded in $\mathnormal{Lip}(0,\infty; H_{\loc}^{-L}(\mathbb R^2;\mathbb R^2))$, for some $L>5/2$.
\end{cor}
\begin{proof}
Since $\nabla^\perp \psi_n=H V_n$ with $H\in C^{\infty}(\mathbb R^2; M_{2\times 2})$ and $V_n\in \mathnormal{Lip}(0,\infty; H_{\loc}^{-L}(\mathbb R^2;\mathbb R^2))$ then $\nabla^\perp\psi \in \mathnormal{Lip}(0,\infty; H_{\loc}^{-L}(\mathbb R^2;\mathbb R^2))$.
\end{proof}

\begin{lemma}\label{lemma2_app} Assume $\{u_n\}$ is a sequence of smooth, helical, divergence-free and helical swirl-free vector fields, uniformly bounded in $\mathnormal{Lip}(0,\infty;$ $ H_{\loc}^{-L}(\dom;\mathbb R^3))$. Then, $\{V_n\}_n$ is uniformly bounded in $\mathnormal{Lip}((0,T); H_{\loc}^{-L}(\mathbb R^2;\mathbb R^2))$.
\end{lemma}
\begin{proof}  First note that, from \eqref{u&V}, it follows that
\[V_n(t,y)=m_{-x_3/\kappa}(u_{1,n}, u_{2,n})(t,m_{-x_3/\kappa}y,x_3), \mbox{ for all } y\in \mathbb R^2, x_3 \in (-\pi\kappa, \pi\kappa).\]

Let $U\subset \mathbb R^2$ be an open and bounded set and let $\mathcal O = U\times (-\pi\kappa,\pi\kappa)$. We claim that, for some $C=C(\kappa, L, |U|)>0$, we have
\[\|V_n(t,\cdot)\|_{H^{-L}(U)}\leq C\|u_n(t,\cdot)\|_{H^{-L}(\mathcal O)}, \text{ for all } t\in [0,T],\]
which, in turn, implies that $\{V_n\}_n$ is uniformly bounded in $\mathnormal{Lip}((0,T); H_{\loc}^{-L}(\mathbb R^2;\mathbb R^2))$ as desired.

To establish the claim first recall that 
\[\|V_n(t,\cdot)\|_{H^{-L}(U)}=\sup_{F\in H_0^L(U), \, F \neq 0}\frac{|\langle V_n(t,\cdot),F\rangle|}{\|F\|_{H_0^L(U)}}.\]
Clearly, if $F\in H_0^L(U)$ then $f = f(x) := (F \circ \planar) (x)$, $x \in \mathcal O$, where $\planar$ was introduced in \eqref{eq:planar}, belongs to $H_{0,\per}^{L}(\mathcal O)$. Indeed, using the generalized Fa\`a di Bruno formula (see \cite[Theorem 1]{HEMM03}) we obtain that for all multi-index $\beta$, with $|\beta|\leq L$, we have that

\[(D_x^\beta  f)(x)=\sum_{|\sigma|\leq |\beta|}\beta! (D^\sigma F)(\planar(x))\sum_{E_\sigma} \prod_{i=1}^2\prod_{G_\beta}\frac{1}{e_{i,\gamma^i!}}\left(\frac{1}{\gamma^i!}D^{\gamma^i}(\planar)_i(x)\right)^{e_{i,\gamma^i}},\]
where
\[E_\sigma=\left\{(e_{1,\gamma^1},e_{2,\gamma^2})\in  \mathbb N^2: \sum_{|\gamma^i|\leq |\beta|}e_{i,\gamma^i}=\sigma_i, 1=1,2\right\}\]
\[G_\beta=\left\{(\gamma^1, \gamma^2): \gamma^i\in \mathbb N^3,  1\leq |\gamma^i|\leq |\beta|, i=1,2; \sum_{i=1}^2\sum_{|\gamma^i|\leq |\beta|}e_{i,\gamma^i}\gamma^i=\beta\right\}.\]

Since $|D^{\gamma^i}(\planar)_i(x)|\leq c(1+|x_H|)$, $i=1,2$, we find
\[\| f\|_{H_{0,\per}^{L}(\mathcal O)}\leq C\|F\|_{H_{0}^{L}(U)},\]
with $C=C(\kappa, L, |U|)>0$.

Hence, \[\|u_n(t,\cdot)\|_{H^{-L}(\mathcal O)}\geq \sup_{F\in H_{0}^L(U), F \neq 0}\frac{|\langle u_n(t,\cdot), F\circ \planar \rangle|}{\| F\circ \planar\|_{H_{0,\per}^L(\mathcal O)}}\geq \sup_{F\in H_{0}^L(U), F \neq 0}\frac{|\langle u_n(t,m^{-1}_{x_3/\kappa}(\cdot),x_3),F\rangle|}{C\|F\|_{H_{0}^L(U)}}.\]

Therefore,
\[\|V_n(t,\cdot)\|_{H^{-L}(U)}\leq \sup_{F\in H_0^L(U), F \neq 0}\|m_{-x_3/\kappa}\|\frac{|\langle u_n(m_{-x_3/\kappa}(\cdot),x_3),F\rangle|}{\|F\|_{H_0^L(U)}}\leq C\|u_n(t,\cdot)\|_{H^{-L}(\mathcal O)}.\]
\end{proof}

\bibliographystyle{abbrv}
\bibliography{EulerHelical} 

\end{document}